\documentclass[10pt]{article}
\newcommand{\ddate}{December 8 2026}

\date{\ddate}
\usepackage[matrix,arrow,curve]{xy}
\usepackage{amssymb,amsthm}
\usepackage{graphicx}

\usepackage{tikz}
\usetikzlibrary{backgrounds,shapes.geometric,positioning}

\newtheorem{dummy}{anything}[section]
\newtheorem{Theorem}[dummy]{Theorem}
\newtheorem{Lemma}[dummy]{Lemma}
\newtheorem{Proposition}[dummy]{Proposition}
\newtheorem{Corollary}[dummy]{Corollary}

\newtheorem{Addendum}[dummy]{Addendum}

\newtheorem{Example}[dummy]{Example}

\newtheorem{Remark}[dummy]{Remark}
\newtheorem{Remarks}[dummy]{Remarks}

\newcommand{\bbr}{{\mathbb R}}

\newcommand{\bbz}{{\mathbb Z}}
\newcommand{\bbq}{{\mathbb Q}}

\newcommand{\calc}{{\mathcal C}}

\newcommand{\calg}{{\mathcal G}}
\newcommand{\calh}{{\mathcal H}}

\newcommand{\calm}{{\mathcal M}}

\newcommand{\calt}{{\mathcal T}}

\newcommand{\mancqfd}{\hfill \ensuremath{\Box}}

\newcommand{\pcirc}{\kern .7pt {\scriptstyle \circ} \kern 1pt}
\newcommand{\tpcirc}{\kern .7pt {\scriptstyle \tilde\circ} \kern 1pt}
\newcommand{\mun}{{-1}}

\renewcommand{\:}{\colon}

\newcommand{\beq}[1]{\begin{equation}\label{#1}}
\newcommand{\eeq}{\end{equation}}

\newcommand{\sk}[1]{\vskip #1 mm}
\newcommand{\hsk}[1]{\hskip #1 mm}

\newcommand{\eqref}[1]{(\ref{#1})}
\newcommand{\hfl}[2]{\smash{\mathop{\hbox to 1 truecm{\kern %
3pt\rightarrowfill\kern 3pt}}%
\limits^{\scriptstyle#1}_{\scriptstyle#2}}}
\newcommand{\cqfd}{\unskip\kern 6pt\penalty 500%
\raise -2pt\hbox{\vrule\vbox to10pt{\hrule width %
4pt\vfill\hrule}\vrule}\smallskip}
\newcommand{\proref}[1]{Proposition~\ref{#1}}
\newcommand{\remref}[1]{Remark~\ref{#1}}
\newcommand{\lemref}[1]{Lemma~\ref{#1}}
\newcommand{\corref}[1]{Corollary~\ref{#1}}
\newcommand{\thref}[1]{Theorem~\ref{#1}}
\newcommand{\exref}[1]{Example~\ref{#1}}

\newcommand{\secref}[1]{Section~\ref{#1}}

\newcommand{\dfn}[1]{{\it #1}}

\newcommand{\dia}[1]{\begin{array}{c}{\xymatrix@C-3pt@M+2pt@R-4pt{#1 }}\end{array}}

\newcommand{\fl}[1]{\buildrel{#1}\over{\longrightarrow}}

\newcommand{\onto}{\twoheadrightarrow}
\newcommand{\into}{\rightarrowtail}

\newcommand{\topcw}{{\rm Top}_{\scriptscriptstyle\rm CW}^{\scriptscriptstyle\bullet}}

\title{On geomorphisms with a fixed target \\ and Hopf problems}
\author{Jean-Claude HAUSMANN}
\date{\ddate}

\begin{document}

\maketitle

\tableofcontents

\begin{abstract}
Let $\varphi\:\Gamma\to G$ be a homomorphism between finitely presented groups and let $M$ be a
closed oriented manifold of dimension $n$ with $\pi_1(M)\cong G$. We say that $\varphi$
is a \dfn{geomorphism toward $M$} if there exists a map $f\:N\to M$, where $N$ is a
closed oriented manifold of dimension $n$ with $\pi_1(M)\cong \Gamma$, such that
$\pi_1f =\varphi$ and $f$ is of nonzero degree (see more precise definitions in the
introduction). In this paper, we establish necessary and sufficient conditions on $\varphi$ to be a geomorphism toward $M$. Amongst examples, we show that the historical non-hopfian epimorphisms are geomorphisms.
\end{abstract}

\section{Introduction}\label{introandNot}

Realizing group homomorphisms as $\pi_1f$ for a map $f$ of nonzero degree between closed manifolds
poses interesting problems, going back to works by Hopf \cite{hopf1931}. The study of such problems
requires some technical $\pi_1$-identifications, so we start by fixing a few conventions.

We work in the pointed topological category $\topcw$ of pointed spaces having the homotopy of a CW-complex; the maps are continuous and pointed and homotopies fix the base point. To lighten the exposition, the base point is usually omitted from the notation. Note that smooth pointed manifolds are objects of $\topcw$.

Choosing a functorial construction for the classifying space $BG$ of a discrete group $G$
(see e.g. \cite[Example~1B.7]{Hatcher}) provides a functor
$B\: {\rm Grp}\to \topcw$, with $BG$ an Eilenberg-McLane space $K(G,1)$.
Let $G$ be a finitely presented group. Consider the class $\calc_G^n$ of pairs $(M,j_M)$,
where
\begin{itemize}
\item[-] $M$ is a (pointed) closed oriented (smooth) manifold of dimension $n$ and
\item[-] $j_M\:M\to BG$ is a $2$-connected map.
\end{itemize}

Note that the second condition implies that $M$ is connected.
The (pointed) homotopy class of $j_M$ determines and is determined by an isomorphism \\
$\pi_1(M)\fl{\cong} G$. Only this pointed homotopy class will matter; this enables us, when needed and using standard constructions, to replace $j_M$ by, for instance, a Serre fibration.

Let $\Gamma$ be another finitely presented group and let $\varphi\:\Gamma\to G$ be a homomorphism.
We say that $\varphi$ is a \dfn{geomorphism toward $(M,j_M)$} if there exists
$(N,j_N)\in \calc_\Gamma^n$ and a map $f\:N\to M$ of nonzero degree making the following diagram
$$
\dia{
N \ar[r]^f \ar[d]^(.42){j_N} & M \ar[d]^(.42){j_M} \\
B\Gamma \ar[r]^{B\varphi} & BG
}
$$
is homotopy commutative. We also say that $f$ \dfn{realizes} $\varphi$. By abuse of language, we may say that $f$ is a \dfn{geomorphism toward $M$}, but one should keep in mind that the map $j_M$ is definitely part of the data.
We also say that $\varphi\:\Gamma\onto G$ \dfn{is a geomorphism} if it is a geomorphism toward $(M,j_M)$
for some $(M,j_M)\in\calc_G^n$.
The main problem of this paper is: {\it given $(M,j_M)\in\calc_G^n$, which homomorphisms $\varphi\:\Gamma\to G$ are geomorphisms toward $(M,j_M)$}?

Geomorphisms were introduced in \cite{hausmannFdPb}, following a question by Sylvain Cappell.
The setting was slightly different: the target
$M$ was not given and more control was required on the degree of $f$. Also, the manifolds
$M$ and $N$ in  \cite{hausmannFdPb} are given with an identification of their fundamental group with
$G$ or $\Gamma$; such identifications are here replaced by the maps $j_M$ or $j_N$.
Some results of \cite{hausmannFdPb} are reproved here but the present paper is self contained.

\sk{1}
We finish this introduction with a few remarks.

\begin{Remarks}\label{grems} \rm

(1) We think of our manifolds to be smooth but, for the results of this paper, we could as well work work with PL or topological manifolds (we do not know if there is a difference for geomorphisms between smooth and topological manifolds, in particular when $n=4$). Maps between manifolds are just supposed to be continuous.

(2) Of course, for $\varphi\:\Gamma\onto G$ to be a geomorphism, the groups $\Gamma$ and $G$ must be fundamental
groups of closed manifolds. In dimension $2$ and $3$, this imposes restrictions. We shall not consider these low dimensional cases and restrict ourself to $n\geq 4$, where the only restriction for $\Gamma$ and $G$ is
to be finitely presented.

(3) \ In order to be a geomorphism, the image $I$ of $\varphi$ must be of finite index in $G$.
Indeed, let $r\:\tilde M_I\to M$ be the cover of $M$ with $\pi_1(\tilde M_I)=I$. The map $f\:N\to M$ factors through $f_I\:N\to \tilde M_I$ and, if $I$ is of infinite index in $G$, then $H_n(\tilde M_I)=0$. Observe that $\varphi$ is a geomorphism toward $(M,j_M)$ if and only if $\varphi_I\:\Gamma\to I$ is a geomorphism toward $(\tilde M_I,j_M\pcirc r)$. Thus, without loss of generality for the sake of our problem, we shall restrict ourselves to the case where
$\varphi$ is an epimorphism.
\end{Remarks}

The paper is organized as follows. In \secref{Sgencon}, we show that geomorphisms are closed for some general constructions, like direct and free products. In \secref{ShtyPbm}, the condition "being a geomorphism toward $(M,j_M)$" is reduced to a homotopy problem, which produces sufficient conditions in \secref{SsuffCond}.
Homological necessary conditions are given in \secref{ShomolNecessCond}. A systematic source of geomorphisms is
given in \secref{Ssysex} using techniques of Baumslag-Dyer-Heller~\cite{BaumslagandAL}. In \secref{Schar},
a characteristic class $\theta_\varphi^\bbq$ is introduced, whose vanishing is necessary for $\varphi$
being a geomorphism
toward any $(M,j_M)\in\calc_G^n$; this vanishing is also sufficient when $M$ has sparse enough cohomology.
In \secref{amalandHNN}, techniques are developed to produce geomomorphisms out of amalgamated products and HNN-extension. Finally, \secref{Selfgeo} is devoted to self-geomorphisms, i.e. geomorphism from $(M,j_M)$
toward itself. Examples are produced with historical non-hopfian self-epimorphisms. These constructed
self-geomorphisms are not of degree $\pm 1$, so the classical Hopf problem remains open (see  \remref{RHopf}).

\sk{2}\noindent
{\bf Acknowledgments: }
The author is grateful to Pierre de la Harpe and Kenneth Brown for useful discussions.

\section{General constructions}\label{Sgencon}

Geomorphisms are obviously closed under certain operations. For instance, let
$\varphi_i\:\Gamma_i\onto G_i$ ($i=1,2$) be epimorphisms and let
$(M_i,j_i)\in \calc_{G_i}^{n_i}$. Let $f_i\:N_i\to M_i$ be maps realizing $\varphi_i$. Then
\begin{itemize}
\item[(a)] $f_1\times f_2\: N_1\times N_2 \to M_1\times M_2$ realizes
$\varphi_1\times \varphi_2\: \Gamma_1 \times \Gamma_2 \onto G_1 \times G_2$.
\item[(b)] If $n_1=n_2$, then \ $f_1\sharp f_2\: N_1\sharp N_2 \to M_1\sharp M_2$ realizes
$\varphi_1 *\varphi_2\: \Gamma_1 * \Gamma_2 \onto G_1 * G_2$.
\item[(c)] if $M_1=N_2$, then \ $f_2\pcirc f_1\: N_1\to M_2$ realizes
$\varphi_2\pcirc\varphi_1\: \Gamma_1\onto G_2$.
\end{itemize}

Here are now less obvious results.

\begin{Proposition}\label{compoGeo}
Let \hsk{-4}
\raisebox{0.6ex}{
$
\dia{
\hat\Gamma \ar@{>>}[r]^{\hat\varphi} & \Gamma \ar@{>>}[r]^{\varphi} & G
}
$} \hsk{-3}
be epimorphisms between finitely presented groups. Let $(M,j_M)\in \calc^n_G$ with $n\geq 4$.
If $\varphi\pcirc\hat\varphi$ is a geomorphism toward $(M,j_M)$, then
$\varphi$ is a geomorphism toward $(M,j_M)$.
\end{Proposition}

\begin{proof}
By hypotheses, there exists $(\hat N,j_{\hat N})\in \calc_{\hat\Gamma}^n$ and a nonzero degree map
$\hat f\:\hat N\to M$ fitting in a homotopy commutative diagram
\beq{compoGeo1}
\dia{
\hat N \ar[rr]^{\hat f} \ar[d]^(0.45){j_{\hat N}}   && M \ar[d]^(0.45){j_{M}} \\
B\hat\Gamma \ar[r]^{B\hat\varphi} & B\Gamma \ar[r]^{B\varphi} & BG
}
\eeq
As $\ker\hat\varphi \subset \ker(\varphi\pcirc\hat\varphi)$ and $n\geq 4$,
one can construct a cobordism $(W,\hat N,N)$, where
$$
W = \hat N\times [0,1] \cup \{\hbox{$2$-handles}\}
$$
such that $j_{\hat N}$ extends to a $2$-connected map $j_W\:W\to B\Gamma$ and
$\hat f$ extends to $f_W\:W\to M$. Hence, Diagram~\eqref{compoGeo1} becomes
$$
\dia{
\hat N \ar@/^9pt/[rr]^{\hat f} \ar[d]^(0.45){j_{\hat N}} \ar[r] & W \ar[r]_{f_W}
\ar[d]^(0.45){j_W}
& M \ar[d]^(0.45){j_{M}} \\
B\hat\Gamma \ar[r]^{B\hat\varphi} & B\Gamma \ar[r]^{B\varphi} & BG
}
$$
The inclusion $\alpha\:N\hookrightarrow W$ is $n$-connected. Therefore,
$j_N=j_W\pcirc \alpha\: N\to B\Gamma$ is $2$-connected and
$(N,j_N)\in\calc_\Gamma^n$. The map $f=f_W\pcirc\alpha\:N\to M$ realizes $\varphi$ and thus $\varphi$ is is a geomorphism toward $(M,j_M)$.
\end{proof}

\begin{Corollary}\label{compoGeoCor}
Let $G$ be a finitely presented group and let $(M,j_M)\in\calc_G^n$. Suppose that there exists a geomorphism $\psi\:F\onto G$ toward $(M,j_M)$ with $F$ being a free group. Then any epimorphism
$\varphi\:\Gamma\onto G$ with $\Gamma$ finitely presented is a geomorphism toward $(M,j_M)$.
\end{Corollary}

\begin{proof}
Since $\varphi$ is surjective and $F$ is free, there is a factorization
$$
\dia{
F \ar@{>>}[rr]^\psi  \ar@{-->}[rd] &&  G \\
 & G \ar@{>>}[ru]^\varphi
}
$$
Therefore, if $\psi$ is a geomorphism toward $(M,j_M)$, so is $\varphi$ by \proref{compoGeo}.
\end{proof}

\section{Reduction to a homotopy problem}\label{ShtyPbm}

Let $(M,j_M)\in\calc_G^n$. Consider $j_M$ as a Serre fibration
$$
\tilde M \to M \fl{j_M} BG
$$
where $\tilde M$ is the universal covering of $M$.
The epimorphism $\varphi$ also produces a Serre fibration
$$
BK \to B\Gamma \fl{B\varphi} BG  \, ,
$$
where $K=\ker\varphi$. Let us form the pull-back fibrations
\beq{pbdia}
\dia{
& \tilde M \ar[r]^= \ar[d] & \tilde M  \ar[d]  \\
BK \ar[r] \ar[d]^= & X_\varphi \ar[r]^{b_\varphi}   \ar[d]_{j_X} & M \ar[d]^{j_{\scriptscriptstyle M}} \\
BK \ar[r] & B\Gamma \ar[r]^{B\varphi} & BG  \ar@{}[ul]|{\rm PB}
}  \ .
\eeq

\begin{Lemma}\label{pbdiaLemma}
Suppose that $n\geq 4$. Then, the following three conditions are equivalent.

\begin{itemize}
\item[(a)] The epimorphism $\varphi$ is a geomorphism toward $(M,j_M)$;
\item[(b)] $H_*b_\varphi\: H_*(X_\varphi;\bbq)\to H_*(M;\bbq)$ is surjective;
\item[(c)] $H_nb_\varphi\: H_n(X_\varphi;\bbq)\to H_n(M;\bbq)$ is surjective.
\end{itemize}
\end{Lemma}

The proof relies on the following classical consequence of Poincar\'e duality,
will also be used a couple of times in this paper.

\begin{Lemma}\label{pbdiaLemmahelp}
Let $f\: N\to M$ be a map of nonzero degree. Then $H_*f\: H_*(N:\bbq) \to H_*(M:\bbq)$ is surjective and $H^*f\: H^*(M:\bbq) \to H^*(N:\bbq)$ is injective.
\end{Lemma}

\begin{proof}
For a closed oriented manifold $R$ of dimension $n$, denote by
$$
{\rm PD} = {\rm PD}_R \: H^k(R;\bbz)\fl{\approx} H_{n-k}(R;\bbz)
$$
its Poincar\'e duality isomorphism ${\rm PD}(\beta)= \beta\cap [R]$. If $f\:N\to M$ is a map of degree $d$, we abbreviate as usual
$H_*f\:H_*(N;\bbz) \to H_*(M;\bbz)$ by $f_*$ and $H^*f\:H^*(M;\bbz) \to H^*(N;\bbz)$ by $f^*$. One has
\begin{eqnarray}\label{pdarray}
f_* \pcirc {\rm PD}_N  \pcirc f^* (u) &=&
 f_*(f^* (u) \cap [N])  \nonumber\\ &=&
u\cap f_*([N])  \nonumber\\ &=&
u\cap d [M] = {\rm PD}_M(du) \, .
\end{eqnarray}
Therefore, ${\rm PD}_M^\mun \pcirc f_* \pcirc {\rm PD}_N  \pcirc f^*$ is a rational isomorphism.
As ${\rm PD}_M$ and ${\rm PD}_N$ are isomorphism, this proves the lemma.
\end{proof}

\begin{proof}[Proof of \lemref{pbdiaLemma}]
A map $f\: N\to M$ of nonzero degree realizing $\varphi$ would factor through $X_\varphi$,
so $H_*f$ is surjective. This proves (a)\,$\Rightarrow$\,(b). The implication (b)\,$\Rightarrow$\,(c)
being obvious, it remains to show that (c)\,$\Rightarrow$\,(a).

Suppose that $H_n(X_\varphi;\bbq)\to H_n(M;\bbq)$ is surjective. Since
$H_n(-;\bbq)\approx H_n(-;\bbz)\otimes\bbq$, there exists a class $\beta\in H_n(X_\varphi;\bbz)$ whose image in $H_n(M;\bbz)=\bbz$ does not vanish. By a classical result of Thom \cite[Theorem~III.4]{ThomCMH}
there exists a closed oriented manifold
$N_0$ and a map $g_0\:N_0\to X_\varphi$ such that $H_ng_0([N_0])=k\beta$ for
some (odd) integer~$k$.
As $n\geq 4$, by surgery in dimension $0$ and $1$, one can make $g_0$ cobordant to $g\:N\to X_\varphi$ such that
$N$ is connected and $\pi_1g\:\pi_1(N)\to \pi_1(X_\varphi)=\Gamma$ is an isomorphism.
The post-composition of $g$ with the map $b_\varphi$ shows that $\varphi$ is a geomorphism
toward $(M,j_M)$.
\end{proof}

\section{Some sufficient conditions}\label{SsuffCond}

From \lemref{pbdiaLemma}, we deduce some "positive" results for the existence of geomorphisms with a given target. Let $G$ be a finitely presented group.

\begin{Theorem}\label{easythm}
Let $(M,j_M)\in\calc_G^n$ with $n\geq 4$.
Let $\varphi\:\Gamma\onto G$ be an epimorphism. Suppose that at least one of the following conditions is realized:
\begin{itemize}
\item[(a)]  $\varphi$ splits;
\item[(b)]  $G$ is finite;
\item[(c)]  $H_q(\ker\varphi;\bbq)=0$ for $0<q<n$.
\end{itemize}
Then $\varphi$ is a geomorphism toward $(M,j_M)$.
\end{Theorem}

Note that Condition (c) is realized when $\ker\varphi$ is finite, since then
$H_q(\ker\varphi;\bbq)=0$ for all $q>0$ (see \cite[\S III.10]{BrownBook}).

\begin{proof}
Suppose that $\varphi$ splits.
Then, in Diagram~\ref{pbdia}, the map $B_\varphi$ admits a homotopy section, and so does
the map $b_\varphi$ since the diagram is pull-back. Therefore, the homomorphism $H_nb_\varphi$ is surjective and the result follows from \lemref{pbdiaLemma}.

If $G$ is finite,
then $H_n(\tilde M;\bbq)\to H_n(M;\bbq)$ is an isomorphism and, using Diagram~\eqref{pdarray},
the result follows again from \lemref{pbdiaLemma}.

Finally, suppose that $H_p(M;H_q(B\ker\varphi;\bbq))=0$ for for $0<q<n$.
Therefore, in rational homology, the $E^2$-term of the Serre spectral
sequence of the fibration $b_\varphi$ satisfies $E^2_{p,q}=$ for $0<q<n$. Hence, all the differentials
$d_k$ starting from  $E^k_{n,0}$ vanish, implying that $H_nb_\varphi$ is surjective.
Once more, the result then follows from \lemref{pbdiaLemma}.
\end{proof}

Another consequence of \lemref{pbdiaLemma} is that, for epimorphisms, "being a geomorphism" is a virtual property. Indeed, let $\varphi\:\Gamma\onto G$ be an epimorphism between finitely presented groups. Let $\Gamma_0$ be a subgroup of finite index in $\Gamma$. Since $\varphi$ is onto,  $G_0=\varphi(\Gamma_0)$ is of finite index in $G$, since then the induced map on the right cosets $\Gamma/\Gamma_0\to G/G_0$ is surjective. Let $\varphi_0\:\Gamma_0\onto G_0$ be the restriction of $\varphi$ to $\Gamma_0$.

\begin{Proposition}\label{virt}
Let $(M,j_M)\in \calc_n^G$, with $n\geq 4$ and let $r\:\tilde M_0\to M$ be the covering of $M$ with $\pi_1(\tilde M_0)=G_0$.
Then $\varphi$ is a geomorphism toward $(M,j_M)$ if and only if $\varphi_0$ is a geomorphism toward
$(\tilde M_0,j_M\pcirc r)$.
\end{Proposition}

\begin{proof}
Consider the  homotopy commutative diagram
$$
\dia{
X_0  \ar[rrr]^{b_0}  \ar[ddd]   \ar[rd]^s  &&&  \tilde M_0  \ar[ddd] \ar[ld]_r   \\
& X_\varphi \ar[r]^{b_\varphi} \ar[d]_{j_X}     & M \ar[d]^{j_M}   \\
& B\Gamma \ar[r]^{B\varphi} & BG \\ 
B\Gamma_0 \ar[rrr]^{B\varphi_0}  \ar[ru]   &&&  BG_0  \ar[lu]
}
$$
constructed as follows. The down diagonal arrows are induced by the inclusions $\Gamma_0\into\Gamma$ and $G_0\into G$.
Given $(M,j_M)$ and $\varphi$, we construct a pull-back diagram as in  Diagram~\eqref{pbdia}, here the small square diagram. Now, given $(\tilde M_0,j_M\pcirc r)$ and $\varphi_0$, we construct in the same way a pull-back diagram, here the big square diagram. Let $r_0\:\tilde X_{\varphi,0}\to X_\varphi$ be the covering with
$\pi_1(X_{\varphi,0})=\Gamma_0$. As the big square diagram is pull-back, the covering $r_0$ factors through
$\hat r_0\: X_{\varphi,0}\to X_0$ ($\hat r_0$ is actually a homotopy equivalence, but we do not need that).
If $g\:Y\to Z$ is a map, we denote by $g_*\: H_n(Y;\bbq)\to H_n(Z;\bbq)$ the induced homomorphism on the
$n^{\rm th}$ rational homology group.

The maps $r$ and $r_0$ are finite coverings. By the transfer homomorphism in homology (see \lemref{Ltransfer} in \secref{Stransfer}), the homomorphisms $r_*$ and $r_{0*}$ are surjective and so is $s_*$ since
$r_{0*} = s_*\pcirc\hat r_{0*}$.

We can now prove \proref{virt} using \lemref{pbdiaLemma}. Suppose that $\varphi_0$ is a geomorphism
toward $(\tilde M_0,r\pcirc j_M)$. Then, by
\lemref{pbdiaLemma}, $b_{0*}$ is surjective. As $r_*$ is surjective, one deduce that $b_{\varphi *}$ is surjective, implying that $\varphi$ is a geomorphism toward $(M,j_M)$. Conversely, suppose that $\varphi$ is a geomorphism
toward $(M,j_M)$. Then $b_{\varphi*}$ is onto and thus
$r_*\pcirc b_{0*}= b_{\varphi*}\pcirc s_*$ is surjective. Therefore, there exist a class $\alpha\in H_n(X_0;\bbz)$
whose image in $H_n(\tilde M_0;\bbz)$ does not vanish. As $H_n(\tilde M_0;\bbq)\approx \bbq$, this implies that $b_{0*}$ is surjective and then $\varphi_0$ is a geomorphism toward $(\tilde M_0,r\pcirc j_M)$.
\end{proof}

Other consequences of \lemref{pbdiaLemma} involve the Quillen plus construction.
Recall that if $T$ is a CW-complex and if $P$ is a perfect normal subgroup of $\pi_1(T)$,
the \dfn{Quillen plus construction with respect to $P$} provides a map $q_P\: T\to T^+_P$ characterized up to homotopy by the following two properties:
\begin{itemize}
\item[(1)] $\ker\pi_1q_P=P$;
\item[(2)] $q_P$ is an \dfn{acyclic map}, i.e. its homotopy fiber is acyclic (or, equivalently,
$H_*q_P\:H_*(T;R)\to H_*(T^+_P;R)$ is an isomorphism for any $\pi_1(T^+_P)$-module~$R$).
\end{itemize}
Moreover, $q$ is initial with respect to maps $T\to S$ killing $P$ on the fundamental group
(see e.g. \cite{hauhus}).
For instance, if $\varphi\:\Gamma\onto G$ is an epimorphism such that $K=\ker\varphi$ is perfect,
then there is a factorization of $B\varphi$:
$$
\dia{
B\Gamma \ar[rr]^{B\varphi} \ar[rd]_{q_K}   && BG \\
& (B\Gamma)^+_K  \ar[ru]_{B^+\varphi}
}
$$

\begin{Proposition}\label{plus}
Let $(M,j_M)\in\calc_G^n$ with $n\geq 4$.
Let $\varphi\:\Gamma\onto G$ be an epimorphism such that $K=\ker\varphi$ is perfect.
Suppose that $j_M\: M\to BG$ lifts to a map from $M$ to $(B\Gamma)^+_K$.
Then $\varphi$ is a geomorphism toward  $(M,j_M)$.
\end{Proposition}

\begin{proof}
Let $j\:M\to (B\Gamma)^+_K$ be a lifting of $j_M$. Let it fit into the following commutative diagram
$$
\dia{
X_\varphi \ar[dd]  \ar[rrd]^{b_\varphi} \\
& T \ar[r]_(.45){j^*q_K} \ar[dl] \ar@{.>}[ul]^\beta
&   M \ar[dd]^{j_M} \ar[dl]^(0.45){j} \\
B\Gamma \ar[r]^{q_K} \ar[rrd]_{B\varphi} & (B\Gamma)^+_K \ar[rd]  \\
&& BG
}
$$
Here, the big parallelogram diagram, from $X_\varphi$ to $BG$ is the pull-back diagram of
\eqref{pbdia}. Consider the induced Serre fibration $j^*q_k\:T\to M$. By commutativity of the diagrams and the pull-back property of the big parallelogram, there is a map
$\beta\:T\to X_\varphi$ such that $b_\varphi\pcirc\beta=j^*q_k$. Since $q_k$ is an acyclic map, so is $j^*q_k$. This implies that $H_*j^*q_k\:H_*(T;\bbq)\to H_*(M;\bbq)$ is an isomorphism.
Hence, $H_*b_\varphi\:H_*(X_\varphi;\bbq)\to  H_*(M;\bbq)$ is surjective. \proref{plus} then follows from \lemref{pbdiaLemma}.
\end{proof}

\begin{Example}\rm
In \cite{BaumslagandAL}
Baumslag, Dyer and Heller constructed, for a finite complex $Y$, a group $\calt Y$ such that
\begin{itemize}
\item[(a)]
the classifying space $B\calt Y$ is a finite complex; in particular, $\calt Y$ is finitely presented;
\item[(b)]
there is an acyclic map $\ell_Y\:B\calt Y\to Y$. In particular,
$\pi_1\ell_Y\:\calt Y\to \pi_1(Y)$ is surjective.
\end{itemize}
Take $Y=M$, with $(M,j_M)\in\calc_G^n$ with $n\geq 4$. By \proref{plus}, the epimorphism
$\varphi\:\Gamma=\calt M\onto\pi_1(M)=G$ is a geomorphism toward $(M,j_M)$.
\end{Example}

\begin{Example} \rm More generally, let $(M,j_M)\in\calc_G^n$ with $n\geq 4$.
Let $g\:Y\to M$ be a map admitting a homotopy section, where $Y$ be a finite complex.
Consider the Baumslag-Dyer-Heller acyclic map $B\calt Y\to Y$.
By \proref{plus}, the epimorphism
$$
\varphi :\Gamma=\calt Y\onto\pi_1(Y)\onto\pi_1(M) \fl{\pi_1j_M} G
$$ is a geomorphism toward $(M,j_M)$.
\end{Example}

\section{Homological necessary conditions}\label{ShomolNecessCond}

Let $G$ be a finitely presented group.
Let $(M,j_M)\in\calc_G^n$ with $n\geq 4$.
Let $\varphi\:\Gamma\onto G$ be an epimorphism, where $\Gamma$ is a finitely presented group.
Let $J_M\subset H_*(BG;\bbq)$ be the image of $H_*(M;\bbq)$ under $H_*j_M$.

\begin{Lemma}\label{pbdiaLemmab}
If the epimorphism $\varphi$ is a geomorphism toward $(M,j_M)$ then $J_M$ is contained in the image of $H_*B\varphi$.
\end{Lemma}

\begin{proof}
Let $f\:N\to M$ realizing $\varphi$. By \lemref{pbdiaLemmahelp}, $H_*f\: H_*(N;\bbq)\to H_*(M;\bbq)$ is surjective. The result thus follows by commutativity of Diagram \ref{pbdia}.
\end{proof}

\begin{Corollary}\label{corH2}
If $\varphi$ is a geomorphism toward $(M,j_M)$, then $H_2(BG;\bbq)$ is contained in the image of $H_*B\varphi$.
\end{Corollary}

\begin{proof}
This is because $H_*j_M\:H_2(M;\bbq)\to H_2(BG;\bbq)$ is surjective. Indeed, up to homotopy,
$BG$ may be obtained from $M$ by adding cells of dimension $\geq 3$.
\end{proof}

\begin{Example} \rm (1) Let $\varphi\:F\onto G$ be an epimorphism, where $F$ is a free group and
$G=\bbz^m$ with $m\geq 2$. Then, by \corref{corH2},
$\varphi$ is not a geomorphism, since $H_2(B\bbz^m;\bbq)\neq 0$ while $H_2(BF;\bbq)=0$. The same holds true if $G$ is the
fundamental group of a closed surface of genus $\geq 1$, or more generally for some one-relator group (see \cite[Example 3 p.~37]{BrownBook}).
\sk{1}
(2) No epimorphism $\varphi\:\bbz^2*\bbz^2\onto \bbz^3$ is a geomorphism, since $H_2(\bbz^3;\bbq)\approx \bbq^3$ while $H_2(\bbz^2*\bbz^2;\bbq)=\bbq^2$.
\end{Example}

\section{A systematic source of examples}\label{Ssysex}

A closed manifold $M^n$ ($n\geq 6$) is \dfn{homologically $3$ antisimple}
if $H_k(M;R)=0$ for any $\bbz\pi_1(M)$-module $R$, when $3\leq k \leq n-3$ (see \cite[\S~3.2]{hausmannWMDH}). The easy way to construct such a manifold
is to take $M={\rm Bd U}$, where $U$ is a ($n+1$)-thickening of a finite $2$-complex $L$,
i.e. a regular neighborhood of an embedding of $L$ into some ($n+1$)-manifold with $n\geq 6$. Such an $M$ is actually $3$-antisimple, meaning that $M$ admits a handle decomposition without $k$-handles for $3\leq k \leq n-3$.
Recall that this is a standard way to construct a closed manifolds with a given fundamental group,
going back to works of Max Dehn \cite[Chapter~3,\,\S\,1]{Dehn1912}

\begin{Proposition}\label{Pantis}
Let $\varphi\:\Gamma\onto G$ be an epimorphism such that $K=\ker\varphi$
satisfies $H_1(K;\bbq)=0$. Let $(M,j_M)\in  \calc_G^n$ with $n\geq 6$.
If $M$ is homologically $3$-antisimple,
then $\varphi$ is a geomorphism toward $(M,j_M)$.
\end{Proposition}

\begin{proof} Let $L$ be a finite $2$-dimensional complex together with a $2$-connected map $j_L\:L\to B\Gamma$. Composing $j_L$ with $B_\varphi$ gives a map $j\:L\to BG$, with homotopy fiber
$\tilde L_K$, the covering of $L$ with $\pi_1(\tilde L_K)=K$. Take the pull-back diagram of fibrations
\beq{PantisDia1}
\dia{
\tilde L_K \ar[r] \ar [d]^=& Y \ar[r]^{\hat j} \ar [d] & M  \ar[d]^{j_M}\\
\tilde L_K \ar[r] & L \ar[r]^j & BG
}
\eeq
Since $\tilde L_K$ is $2$-dimensional with $H_1(\tilde L_K;\bbq)=0$ and since
 $M$ is homologically $3$-antisimple, the $E^2$-term of the Serre spectral sequence of the fibration $\hat j$ looks as follows :

 \sk{0}
 \begin{minipage}[t]{8cm}
\sk{1}\hskip 20mm
\scalebox{0.8}{
\begin{tikzpicture}
  \path[draw] (-0.5,0) -- (6.5,0)  ;
  \path[draw] (0,-0.5) -- (0,2.2)  ;
\draw (-1pt,0.72 cm) node[anchor=east] {$1$};
\draw (-1pt,1.5 cm) node[anchor=east] {$2$};
\draw (-0.2 cm,1pt) node[anchor=north] {${\footnotesize 0}$};
\draw (0.9 cm,-0.4pt) node[anchor=north] {${\footnotesize 1}$};
\draw (1.8 cm,-0.4pt) node[anchor=north] {${\footnotesize 2}$};
\draw (3.95 cm,1pt) node[anchor=north] {${\footnotesize n-2}$};
\draw (5.21 cm,1pt) node[anchor=north] {${\footnotesize n-1}$};
\draw (6.1 cm,-1pt) node[anchor=north] {${\footnotesize n}$};
\draw (0,0.2) node[anchor=north] {$*$};
\draw (0.9 ,0.2) node[anchor=north] {$*$};
\draw (1.8 ,0.2) node[anchor=north] {$*$};
\draw (3.95 ,0.2) node[anchor=north]   {$*$};
\draw (5.21 ,0.2) node[anchor=north]   {$*$};
\draw (6.1 , 0.2) node[anchor=north]   {$*$};
\draw (0.06 ,0.98) node[anchor=north] {$0$};
\draw (0.9 ,0.98) node[anchor=north] {$0$};
\draw (1.8 ,0.98) node[anchor=north] {$0$};
\draw (4 cm,0.98) node[anchor=north] {$0$};
\draw (5.2 cm,0.98) node[anchor=north] {$0$};
\draw (6.1 cm,0.98) node[anchor=north] {$0$};
\draw (0.05 ,1.70) node[anchor=north] {$*$};
\draw (0.9 ,1.71) node[anchor=north] {$*$};
\draw (1.8 ,1.73) node[anchor=north] {$*$};
\draw (4 ,1.73) node[anchor=north] {$*$};
\draw (5.2 ,1.73) node[anchor=north] {$*$};
\draw (6.1 ,1.73) node[anchor=north] {$*$};
\draw (3.1 ,2.6) node[anchor=north] {$E^2_{p,q} = H_p(M;H_q(\tilde L_K;\bbq))$};
\end{tikzpicture}
}
\end{minipage}
\begin{minipage}[t]{1cm}
\sk{2.7}
\beq{e2}
\eeq
\end{minipage}

\sk{3}
Since $n\geq 6$, it follows that all the differentials $d_k\:E^k_{n,0}$ vanish, implying that
$H_n(Y;\bbq)\to H_n(M;\bbq)$ is surjective. As $\hat j$ factors through the map
$X_\varphi\fl{b_\varphi} M$ of Diagram \eqref{pbdia}, \proref{Pantis} follows from
\lemref{pbdiaLemma}.
\end{proof}

We now introduce the process of a {\it fat generation} of a finitely presented group $G$, associated to a presentation of $G$. This produces infinitely many geomorphisms $\Gamma\onto G$ and gives interesting examples.

Let $G$ be a finitely presented group. One can say that a \dfn{generation} of $G$ is an epimorphism
$\beta\:F\onto G$, where $F$ is free group of finite rank; one can characterize such a group by saying that $F$ is a finitely presented group such that $BF$ is homotopy equivalent to a finite $1$-dimensional complex.

Analogously, we introduce the notion of a \dfn{fat generation} of $G$: this is an epimorphism
 $\varphi\:\Gamma\onto G$ with perfect kernel, such that $B\Gamma$ is homotopy equivalent to a finite $2$-dimensional complex.

\begin{Proposition} Any finitely presented group admits fat generations.
\end{Proposition}

The proof is essentially a special case of the constructions in \cite{BaumslagandAL}.

\begin{proof}
We first recall the Higman group \cite{higman} with presentation
\beq{higmanPres}
A = \langle a,b,c,d\, |\, a=[a,b], b=[b,c] , c=[c,d], d=[d,a] \rangle
\eeq
where $[x,y]=x^\mun y^\mun xy$.
Obviously, $A$ is perfect and then satisfies $H_2(A;\bbz)=0$, since the above presentation has an equal number of generators and relations. In \cite[Section~4]{DyerVasquez}, it is shown that the $2$-complex associated to the above presentation is homotopy equivalent to $BA$, so $A$ is acyclic. Denote by $A^{*q}$ the free product of $q$ copies of $A$.

Let $G=F_p\big/R$ be a presentation of $G$, where $F_p$ a the free group of rank $p$ and $R$ is the normal closure of $r_1,\dots,r_q\in F_p$. We suppose that the subgroup $R_0$ generated in $F_p$ by
$r_1,\dots,r_q$ is free of rank $q$ (if it is of rank $<q$, we choose other generators of $R_0$).
If $F_q=\langle s_1\dots s_q\rangle$, we choose two monomorphisms
\begin{itemize}
\item[-]  $F_q \into F_p$ with image $R_0$ and
\item[-] $F_q \into A^{*q}$, sending $s_i$ to some non-trivial element of the
i\raisebox{0.5ex}{\small th} copy of $A$.
\end{itemize}

Let $\Gamma$ be the amalgamated product of $F_p$ with  $A^{*q}$ over $F_q$ using the two monomorphisms above. Then  $B\Gamma$ is a finite $2$-dimensional complex (use \cite[Theorem~7.3]{BrownBook}, or \corref{fin2} below).

The epimorphism $F_p\onto G$ extends to an epimorphism $\varphi\:\Gamma \onto G$ by sending
$A^{*q}$ to $1$. Being the normal closure of $A^{*q}$ in $\Gamma$, the group $\ker\varphi$ is perfect.
Thus $\varphi$ is a fat generation of $G$.
\end{proof}

Since the kernel of a fat generation  $\varphi\:\Gamma\onto G$ is perfect, the following statement
is a direct consequence of \proref{Pantis}.

\begin{Corollary}\label{fatgen}
Let $\varphi\:\Gamma\onto G$ be a fat generation of $G$ and let
$(M,j_M)\in  \calc_G^n$ with $n\geq 6$. If $M$ is homologically $3$-antisimple,
then $\varphi$ is a geomorphism toward $(M,j_M)$.  \mancqfd
\end{Corollary}

\begin{Example}\rm
Let  $\varphi\:\Gamma\onto G$ be as in \corref{fatgen} with $G=\bbz^3$.
Let $T=S^1\times S^1\times S^1$. Then,
$\varphi$ is {\it not} a geomorphism toward $M=T\times S^{n-3}$ for any~$n\geq 5$. Indeed, this would contradict \lemref{pbdiaLemmab}, since $\bbq\approx H_3(BG;\bbq)\subset J_M$ while
$H_3(B\Gamma;\bbq)=0$. This contrasts with \corref{fatgen} and shows that $\varphi$ being a geomorphism toward $(M,j_M)$ strongly depends on $M$ and not only on $\varphi$.
\end{Example}

\section{The characteristic class $\theta_\varphi^\bbq$}\label{Schar}

For an epimorphism $\varphi\:\Gamma\onto G$ with $K=\ker \varphi$, we consider its associated
 \dfn{abelianized extension} $\varphi_{\rm ab}$:

\beq{abext}
\dia
{
1 \ar[r] & H_1(K) \ar[r] & \Gamma/[K,K] \ar[r]^(0.65){\varphi_{\rm ab}} & G \ar[r] & 1
} .
\eeq

Recall that an extension $1\to A \to T \to Q\to 1$ with abelian kernel $A$ is determined
up to equivalence by
a (twisted) cohomology class in $\theta\in H^2(Q;A)$ (see \cite[\S~IV.3]{BrownBook}).
This \dfn{characteristic class}  vanishes if and only if the extension splits.
Homotopically, $\theta$ may be seen in $H^2(BQ;A)$ as the first (and only one) obstruction to construct a homotopy section of the fibration $BA\to BT\to BQ$. We pass from these two equivalent settings (algebraic vs homotopic) without further warning.

We denote by $\theta_\varphi \in H^2(G;H_1(K))$ the characteristic class of the extension
\eqref{abext}, and by $\theta_\varphi^\bbq$ the image of $\theta_\varphi$ under the homomorphism
$H^2(G;H_1(K))\to H^2(G;H_1(K;\bbq))$. Here is an example where $\theta_\varphi^\bbq$ vanishes.
\begin{Lemma}\label{LGammaAbelian}
Let $\varphi\:\Gamma\onto G$ be an epimorphism, with $\Gamma$ finitely generated and abelian. Then
$\theta_\varphi^\bbq=0$.
\end{Lemma}

\begin{proof}
Let $K=\ker\varphi$ and let $tG$ be the torsion subgroup of $G$ (note that $G$ is finitely generated and abelian).
Then $G_0=G/tG$ is free abelian, so the projection $G\onto G_0$ admits a section $\sigma\:G_0\into G$.
Let $\varphi_0=\sigma^*\varphi$ be the extension induced from $\varphi$ by $\sigma$. One has a commutative diagram
$$
\dia{
1 \ar[r] & K \ar[r] & \Gamma \ar@{->>}[r]^{\varphi} & G \ar[r] & 1 \\
1 \ar[r] & K \ar[r]  \ar[u]_{=} & \Gamma_0 \ar@{->>}[r]^{\varphi_0} \ar[u]_{\tilde\sigma}   & G_0  \ar[r] \ar[u]_\sigma & 1
}
$$
The characteristic class $\theta_\varphi$ is natural for induced extensions (see \cite[Exercise~1,~p.~94]{BrownBook}), so $H^*\sigma(\theta_\varphi)=\theta_{\varphi_0}$. (Remark: The naturality $\theta_\varphi$ also follows from that it is the first obstruction to get a homotopy section of the fibration $BH_1(K)\to B\hat\Gamma \to BG$.)
Note that $\tilde\sigma$ is injective, thus $\Gamma_0$ is abelian. As $G_0$ is free abelian, the epimorphism $\varphi_0$ splits and thus $H^*\sigma(\theta_\varphi)=0$.

As $tG$ is finite, there is a transfer homomorphism
${\rm tr}^*\: H^*(G_0;H_1(K))\to H^*(G;H_1(K))$ such that ${\rm tr}^*\pcirc H^*\sigma(a)=|tG|\cdot a$ for all
$a\in H^*(G;H_1(K)$) (see \lemref{Ltransfer} in \secref{Stransfer}). As
$H^*\sigma(\theta_\varphi)=\theta_{\varphi_0}=0$, we deduce that
$\theta_\varphi$ is of finite order in $H^2(G;H_1(K))$, which implies that $\theta_\varphi^\bbq=0$.
\end{proof}

The following lemma will be useful.
\begin{Lemma}\label{thetaanihil}
$H^*\varphi(\theta_\varphi)=0$ and $H^*\varphi(\theta_\varphi^\bbq)=0$.
\end{Lemma}

\begin{proof}
Let $\hat\Gamma=\Gamma/[K,K]$. Consider the extension $H_1(K)\into S \onto \Gamma$ induced by $\varphi$ from
$\varphi_{\rm ab}$:
$$
\dia{
1 \ar[r] & H_1(K) \ar[r] & \hat\Gamma \ar@{->>}[r]^{\varphi_{\rm ab}}  & G \ar[r] & 1\\
1 \ar[r] & H_1(K) \ar[r] \ar[u]_{=}   & S \ar@{->>}[r]^{\varphi^*\varphi_{\rm ab}} \ar[u]   & \Gamma \ar[u]_\varphi
 \ar[r] & 1 }
$$

As $\varphi$ admits a lifting through $\hat\Gamma$, the epimorphism $\varphi^*\varphi_{\rm ab}$ splits.
By the naturality of the characteristic class $\theta_\varphi$ (see the proof of \lemref{LGammaAbelian}),
$H^2\varphi(\theta_\varphi)$ is the characteristic class of the extension $\varphi^*\varphi_{\rm ab}$ and then vanishes.
This implies the first equation of the lemma, which in turn implies the second.
\end{proof}

\begin{Proposition}\label{charcl}
If the epimorphism $\varphi\:\Gamma\onto G$ is a geomorphism,
then $\theta_\varphi^\bbq=0$.
\end{Proposition}

\begin{proof}
Let $f\:N\to M$ be a map of degree $d\neq 0$ realizing $\varphi$.
That $\theta_\varphi^\bbq=0$ follows from the following three facts
(with the notations of Diagram~\eqref{pbdia}):

\sk{1}
\noindent (a) $d\cdot \ker H^*f = 0$. This follows from Equation~\eqref{pdarray}.

\sk{1}
\noindent (b) The homomorphism $H^2j_M\:H^2(BG;H_1(K;\bbq))\to H^2(M;H_1(K;\bbq))$ is injective, since, up to homotopy, $BG$ may be obtained from $M$ by adding cells of dimension~$\geq 3$.

\sk{1}
\noindent (c)
$H^2j_M(\theta_\varphi) \in \ker H^2f$.
Indeed, one has $H^2f\pcirc H^2j_M = H^2j_N\pcirc H^2B\varphi$ and $H^2B\varphi(\theta_\varphi)=0$ by
\lemref{thetaanihil}. By (a) and (b), this implies that $d\cdot\theta_\varphi=0$.
Therefore, $\theta_\varphi^\bbq=0$.
\end{proof}

\begin{Corollary}\label{charclCor}
Let $(M,j_M)\in\calc_G^n$ and
let $\varphi\:\Gamma\onto G$ be an epimorphism, with $\Gamma$ finitely presented.
Suppose that $G$ and $K=\ker\varphi$ are
free abelian and that $K$ is central in $\Gamma$. Then, the following conditions are equivalent:
\begin{itemize}
\item[(a)] $\Gamma$ is free abelian;
\item[(b)] $\Gamma$ is abelian;
\item[(c)] $\varphi$ splits;
\item[(d)] $\varphi$ is a geomorphism toward $(M,j_M)$.
\end{itemize}
\end{Corollary}

\begin{proof}
The hypotheses on $\varphi$ make the implications
(a) $\Rightarrow$ (b) $\Rightarrow$ (c) $\Rightarrow$ (a) obvious.
It remains to prove that (c) $\Leftrightarrow$ (d).
As seen in \thref{easythm}, a split epimorphism is a geomorphism.
Conversely, the hypotheses on
$\varphi$ imply that $H^2(G;K)\to H^2(G;K\otimes\bbq)$ is injective. By \proref{charcl}, one has
$\theta_\varphi^\bbq=0$, thus implying that $\theta_\varphi=0$. Therefore, $\varphi$ splits.
\end{proof}

\begin{Example} \rm Let $\calh_m$ be the m-th Heisenberg group, i.e.
the subgroup of $GL_{m+2}(\bbz)$ formed by the matrices

$$
M_{{\mathbf a},{\mathbf b},x} =
\left( \begin{array}{ccc}
1 & {\mathbf a} & x \\
0 & {\mathbf 1}_m & {\mathbf b} \\
0 & 0 & 1 \end{array} \right)    \ ,
$$
where ${\mathbf 1}_m$ is the identity matrix of size $m$, ${\mathbf a}$ is a line vector and
${\mathbf b}$ a column vector, both of length $m$. The correspondence
$M_{{\mathbf a},{\mathbf b},x}\mapsto ({\mathbf a},{\mathbf b})$ produces an epimorphism
$\varphi\:\calh_m\onto \bbz^m\times\bbz^m$ with central kernel $\bbz$.
Since $\calh_m$ is not abelian, $\varphi$ does not split. Therefore, by \corref{charclCor},
$\varphi$ is not a geomorphism.
\end{Example}

The characteristic class $\theta_\varphi$ permits the following improvement of \proref{Pantis}.

\begin{Proposition}\label{PantisB}
Let $\varphi\:\Gamma\onto G$ be an epimorphism between finitely presented groups
satisfying $\theta_\varphi^\bbq=0$.
Let $(M,j_M)\in  \calc_G^n$ with $n\geq 6$.
If $M$ is homologically $3$-antisimple, then $\varphi$ is a geomorphism toward $(M,j_M)$.
\end{Proposition}

This proposition was established in \cite[proof of Theorem~1.3]{hausmannFdPb}. For the
sake of self-containment, we give it below, using our material.

\begin{proof}
Let $K=\ker\varphi$.
As in the proof of \proref{Pantis}, we start with the pull-back diagram \eqref{PantisDia1}
\beq{PantisDia2}
\dia{
\tilde L_K \ar[r] \ar [d]^=& Y \ar[r]^{\hat j} \ar [d] & M  \ar[d]^{j_M}\\
\tilde L_K \ar[r] & L \ar[r]^j & BG
}
\eeq
where $L$ is a finite $2$-dimensional complex together with a $2$-connected map $j_L\:L\to B\Gamma$,
and $j\:L\to BG$ is the composition $j=B\varphi\pcirc j_L$. As for \proref{Pantis},
it suffices to prove that $H_nj\:H_n(Y;\bbq)\to H_n(M;\bbq)$ is surjective and this amounts to the nullity of the differential
\beq{nuldiff}
d^2\: H_n(M;\bbq) = E^2_{n,0} \to E^2_{n-2,1} = H_{n-2}(M;H_1(\tilde L_K;\bbq))
\eeq
in the $E^2$-term of the Serre spectral sequence of $\hat j$. The latter looks as in \eqref{e2}, except that the groups in the first line $E^2_{1,*}$ do not vanish.

On the other hand, consider the abelianized extension $\varphi_{\rm ab}$ of $\varphi$ (see \eqref{abext}):

\beq{abext2}
\dia
{
1 \ar[r] & H_1(K) \ar[r] & \hat\Gamma \ar[r]^(0.5){\varphi_{\rm ab}} & G \ar[r] & 1
} .
\eeq
where $\hat\Gamma=\Gamma/[K,K]$, with characteristic class
$\theta_\varphi\in H^2(G;H_1(K))$. The homomorphism $H_1(K)\to H_1(K;\bbq)$ produces a commutative diagram
\beq{PantisDia3}
\dia{
1 \ar[r] & H_1(K) \ar[r] \ar [d] & \hat\Gamma \ar[r]^(0.5){\varphi_{\rm ab}} \ar[d] & G \ar[d]^=
\ar[r] & 1  \\
1 \ar[r] & H_1(K;\bbq) \ar[r] & \hat\Gamma^\bbq \ar[r]^(0.5){\varphi_{\rm ab}^\bbq} & G
\ar[r] & 1
}
\eeq
whose bottom extension having characteristic class $\theta_\varphi^\bbq\in H^2(G;H_1(K;\bbq))$
(see \cite[Exercise 1.b, p.~94]{BrownBook}). As, by hypothesis $\theta_\varphi^\bbq=0$,
the extension $\varphi_{\rm ab}^\bbq$ splits. Form the pull-back diagram of fibrations
\beq{PantisDia4}
\dia{
BH_1(K;\bbq) \ar[r] \ar [d]^=& Z \ar[r]^{j^\bbq} \ar [d] & M  \ar[d]^{j_M} \ar@/^/@{.>}[l]
\\
BH_1(K;\bbq) \ar[r] & B\hat\Gamma^\bbq \ar[r]^{B\varphi_{\rm ab}^\bbq} & BG
\ar@/^/[l]
}
\eeq
Since $\theta_\varphi^\bbq=0$, the map $B\varphi_{\rm ab}^\bbq$ admits a homotopy section and, as the diagram is pull back, so does the map $j^\bbq$. The pull-back property of \eqref{PantisDia4} provides
a map $\beta\:Y\to Z$ in the top face of the parallelepiped commutative diagram
\beq{parall}
\dia{
\tilde L_K \ar[rr] \ar[rd] \ar[dd]   && Y \ar[rr]^{\hat j}  \ar@{-->}[rd]^\beta \ar[dd]   && M   \ar[dd] \ar[rd]^=   \\
& BH_1(K;\bbq) \ar[rr] \ar[dd] && Z \ar[rr]^(0.41){j^\bbq} \ar[dd] && M \ar[dd] \ar@/^/@{.>}[ll]  \\
 \tilde L_K \ar[rr] \ar[rd] && L \ar[rr] \ar[rd]  && BG  \ar[rd]   \\
& BH_1(K;\bbq)  \ar[rr]  && B\hat\Gamma^\bbq \ar[rr] && BG
}
\eeq
making this top face a morphism of fibration. Its induced morphism
$$
E^2\beta : H_*(M;H_q(\tilde L_K;\bbq)) \fl{} H_*(M;H_q(BH_1(K;\bbq);\bbq))
$$
on the $E^2$-term of the Serre spectral sequence is an isomorphism for $q=0,1$.
As the map $j^\bbq$ splits, the differential $d^2\: H_n(M;\bbq) \to H_{n-2}(M;H_1(BH(K;\bbq)))$
vanishes. Therefore, the differential $d^2\: H_n(M;\bbq) \to H_{n-2}(M;H_1(\tilde L_K;\bbq))$
also vanishes.
\end{proof}

\begin{Remark}\rm
The proof of \proref{PantisB} is shorter if one uses the "folklore" fact that the differential
$d^2\: E^2_{n,0}=H_n(BG;\bbq)\to E^2_{n-2,1}= H_1(BG;H_1(K;\bbq))$ coincides, at least up to sign, with the cap product with $\theta_\varphi^\bbq$. Unfortunately, no proof of this result seems to be published in the literature
(see \cite[in the proof of Proposition~4]{hausmannHopf} for a comment about that).  \mancqfd
\end{Remark}

\begin{Corollary}
Let $A$ be the Higman acyclic group with presentation~\eqref{higmanPres}.
Let $\varphi\:\Gamma\onto A$ be an epimorphism with $\Gamma$ finitely presented.
Let $(M,j_M)\in  \calc_A^n$, with $n\geq 6$, such that $M$ is homologically $3$-antisimple
Suppose that \\ $\dim_\bbq H_1(\ker\varphi;\bbq)<\infty$.
Then $\varphi$ is a geomorphism toward $(M,j_M)$.
\end{Corollary}

Observe that a homologically $3$-antisimple manifold $M$ with $\pi_1(M)\approx A$ is a homology sphere.

\begin{proof}
It is shown in \cite[Section~4]{DyerVasquez} that $A$ has no non-trivial finite dimensional representations over any field. Thus, if $\dim_\bbq H_1(\ker\varphi;\bbq)<\infty$, it follows that $A$ acts trivially on $H_1(\ker\varphi;\bbq)$, and, as $A$ is acyclic, one has
$H^2(A;H_1(\ker\varphi;\bbq))=0$. Therefore, $\theta_\varphi^\bbq=0$ and the result follows from
\proref{PantisB}.
\end{proof}

\section{Examples with amalgamated products and HNN-extensions}\label{amalandHNN}

In this section, we construct, using amalgamated products and HNN-extensions, more families of epimorphisms
$\varphi\:\Gamma\onto G$ satisfying $\theta_\varphi^\bbq=0$. We have seen in \proref{PantisB} that they can be used to produce geomorphisms toward homologycally $3$-antisimple manifolds. Some of them will be used to construct self-geomorphisms in \secref{Selfgeo}.
The results of this section rely on statements about transfer homomorphisms
which are proven in Subsection~\ref{Stransfer} below.

Let $G$ be a group. By a $\bbz G$-module $\calm$ we mean a right module when used in $H^*(BG;\calm)$, or a left module when used in $H_*(BG;\calm)$. This ambiguity is innocuous, since one passes from the right to the left version by
the formula $g\cdot x := x\cdot g^\mun$. To lighten the exposition, we use the language of cohomology of groups, writing for instance $H^*(G;\calm)$ instead $H^*(BG;\calm)$.


\subsection{On transfer homomorphisms}\label{Stransfer}

The following transfer lemma is classical. We give anyway a proof of it, adapted to our setting and its developments.

\begin{Lemma}\label{Ltransfer}
Let $\psi\:H\into G$ be an injective homomorphism such that \\ $[G:\psi(H)]=m<\infty$.
Let $\calm$ be a $\bbz G$-module. Then there exists transfer homomorphisms
$$
{\rm tr}_*\: H_*(G;\calm) \to H_*(H;\calm)  \quad \hbox{ and } \quad
{\rm tr}^*\: H^*(H;\calm) \to H^*(G;\calm)
$$
such that
\beq{transferForm}
\psi_*\pcirc {\rm tr}_*(a) = m\cdot a  \quad \hbox{ and } \quad
{\rm tr}^*\pcirc \psi^*(\alpha) = m\cdot \alpha   \ .
\eeq
In particular, if $\calm$ is a $\bbq G$-module, then $\psi_*$ is surjective and $\psi^*$ is injective.
\end{Lemma}

\begin{proof}
Let $r\:\widetilde{BG}_{\psi(H)}\to BG$ be the covering of $BG$ such that $\pi_1(\widetilde{BG}_{\psi(H)})=\psi(H)$.
The map $B\psi\: BH\to BG$ admits a lifting $h$ through $\widetilde{BG}_{\psi(H)}$:
$$
\dia{
& \widetilde{BG}_{\psi(H)} \ar[d]^r   \\
BH \ar[r]^{B\psi} \ar@{-->}[ru]^h & BG
} .
$$
Since these spaces are aspherical and have the homotopy type of CW-complexes, the map $h$ is a homotopy equivalence.
Therefore, $h$ identifies $B\psi$ with the $m$-sheeted covering $r$.

Let $X$ be a space, let $G=\pi_1(X)$ and let $\calm$ be a $\bbz G$-module.
To define $H_*(X;\calm)$, we use
the singular $\bbz G$-chain complex $C_*^{\bbz G}(X)$, i.e.
$C_k^{\bbz G}(X)$ is the free $\bbz G$-module generated by the singular $k$-simplices $\sigma\:\Delta^k\to X$
(simplices are of course not pointed).
Then $H_*(X;\calm)$ is the homology of the chain complex $C_*^{\bbz G}(X)\otimes_{\bbz G}\calm$.
Analogously, $H^*(X;\calm)$ is the homology of $\hom_{\bbz G}(C_*^{\bbz G}(X),\calm)$.

If $r\:\tilde X\to X$ is a $m$-sheeted covering,
the transfer map is then induced in degree $k$ by the map ${\rm tr}\: C_k^{\bbz G}(X) \to C_k^{\bbz G}(\tilde X)$
given on a singular simplex $\sigma\:\Delta^k\to X$ by
$$
{\rm tr}(\sigma)=\sum_{\tilde\sigma} \tilde\sigma     \ ,
$$
where the sum ranges over all the $m$ liftings $\tilde\sigma\:\Delta^k\to \tilde X$ of $\sigma$.
As $\rm{tr}\pcirc r_*(\sigma)= m\sigma$, Formulae~\eqref{transferForm} are clear (compare \cite[(E) p.82]{BrownBook}).
\end{proof}

We shall need some functoriality for the transfer homomorphisms. This seems not documented in the literature
and is presumably true only in very special cases. What we need is the following statement.

\begin{Lemma}\label{LtrFun}
Let
\beq{LtrFun1}
\dia{
H_0 \ar@{>->}[r]^\phi \ar@{>->}[d]^{\psi} & H \ar@{>->}[d]^\theta \\
G_0 \ar@{>->}[r]^\lambda & G
}
\eeq
be a commutative diagram of groups and injective homomorphisms, such that
$$
[G_0:\psi(H_0)]=[G:\theta(H)]=m
\quad  \hbox{and} \quad
[H:\phi(H_0)]=[G:\lambda(G_0))]=n
$$
with $m,n<\infty$.
Then, for any $\bbz G$-module $\calm$, the transfer homomorphisms for $\psi$ and $\theta$
enjoy the commutation relations
\beq{transferFormF}
\phi_*\pcirc {{\rm tr}_\psi}_* = {{\rm tr}_\theta}_*\pcirc\lambda_* \ : H_*(G_0;\calm) \to  H_*(H;\calm)
\eeq
and
\beq{transferFormFcoh}
\lambda^*\pcirc{\rm tr}_\theta^* = {\rm tr}_\psi^*  \pcirc\phi^*  \ :  H^*(H;\calm) \to  H^*(G_0;\calm)  \, .
\eeq
\end{Lemma}

\begin{proof}
We first replace Diagram~\eqref{LtrFun1} by the strictly commutative diagram
\beq{LtrFun11}
\dia{
X \ar[r]^\alpha \ar[d]^\mu & Y \ar[d]^\nu \\
V \ar[r]^\beta  & W
}
\eeq
where each arrow is a finite covering, of index $m$ for $\mu$ and $\nu$ and of index $n$ for $\alpha$ and $\beta$.
Indeed, construct the following homotopy commutative diagram
\beq{tranBigDia}
\dia{
X \ar[rrr]^\alpha \ar[ddd]^\mu \ar[rd]^{\simeq}    &&& Y \ar[ddd]^\nu  \ar[dl]_{\simeq}   \\
&  BH_0 \ar[r]^{B\phi} \ar[d]^{B\psi} & H \ar[d]^{B\theta} \\
& BG_0 \ar[r]^{B\lambda} & BG \\
V \ar[rrr]^\beta \ar[ru]^{\simeq}  &&& W \ar[ul]_{\simeq}^j
}
\eeq
as follows. The inside square diagram is obtained by applying the classifying functor
$B\: {\rm Grp}\to {\rm Top}^{\scriptscriptstyle\bullet}_{\rm CW}$
to~\eqref{LtrFun1}; it is then strictly commutative. Let $W$ be a CW-complex together with a homotopy equivalence
$j\:W\to BG$. Let $\tilde W$ be the universal covering of $W$. Then $W = \tilde W / G$.
Seeing $H_0,H,G_0$ as subgroups of $G$ by
Diagram~\eqref{LtrFun1}, the outer strictly commutative square
and the diagonal homotopy equivalences are obtained by defining
$$
X=\tilde W /H_0 \ , \  Y=\tilde W / H  \ , \  V=\tilde W / G_0 \ .
$$

Let $\sigma\:\Delta^k\to V$ be a singular $k$-simplex of $V$ and let $\sigma'=\beta\pcirc\sigma\:\Delta^k\to W$.
Set $v=\sigma(1,0,\dots,0)$ and $w=\beta(v)$. One has
$$
\beta^\mun(w)=\{v=v_1,v_2,\dots,v_n\}  \quad \hbox{and} \quad  \nu^\mun(v)=\{y_1,\dots,y_m\} \ .
$$
As a composition of finite sheeted coverings,
$\nu\pcirc\alpha=\beta\pcirc\mu$ is a $(m\times n)$-covering. Therefore,
$A=(\nu\pcirc\alpha)^\mun(w)=(\beta\pcirc\mu)^\mun(w)$ is a set of $m\times n$ distinct elements
$$
A=\big\{ x_{ij} \mid i=1,\dots m  \hbox{ and } j=1\dots n \big\} \subset X
$$
with $\alpha(x_{ij})=y_j$ and $\mu(x_{ij})=v_i$.  Therefore, the transfer homomorphism $\rm{tr}_\mu\:C_*^{\bbz G}(V)\to C_*^{\bbz G}(X)$ satisfies
$$
\rm{tr}_\mu(\sigma) = \sum_{j=1}^m \tilde\sigma_{1j}
$$
where $\tilde\sigma_{1j}\:\Delta^k\to X$ is the lifting of $\sigma$ such that $\tilde\sigma_{1j}(1,0,\dots,0)=x_{1j}$. In the same way,
$$
\rm{tr}_\nu(\sigma') = \sum_{j=1}^n \tilde\sigma_j'
$$
where $\tilde\sigma_j'\:\Delta^k\to X$ is the lifting of $\sigma'$ such that $\tilde\sigma_j(1,0,\dots,0)=y_j$.
As \\
$
\alpha\pcirc\tilde\sigma_{1j}=\tilde\sigma'_j  \ ,
$
one has $\alpha\pcirc\rm{tr}_\mu(\sigma) = \rm{tr}_\nu(\beta\pcirc\sigma)$, whence
$$
\alpha\pcirc\rm{tr}_\mu = \rm{tr}_\nu\pcirc\beta \ : C_*^{\bbz G}(V) \to C_*^{\bbz G}(Y) \ ,
$$
from which Formulae~\eqref{transferFormF} follow.
\end{proof}

\begin{Addendum}[Addendum to \lemref{LtrFun}]\label{LtrFunAdd}
Let $T$ be a group. Then \lemref{LtrFun} holds true if Diagram~\eqref{LtrFun1}
is replaced by
\beq{LtrFun1Add}
\dia{
H_0 \ar@{>->}[r]^(0.45){(\phi,1)} \ar@{>->}[d]^{\psi} & H\times T \ar@{>->}[d]^{\theta\times{\rm id}} \\
G_0 \ar@{>->}[r]^(0.45){(\lambda,1)} & G\times T
}
\eeq
with the same hypotheses on $\varphi,\theta,\psi$ and $\lambda$.
\end{Addendum}

\begin{proof}
We just follow all the steps of the proof of \lemref{LtrFun} with little adaptations: for example,
Diagram~\eqref{LtrFun11} should be replaced by
\beq{LtrFun11Add}
\dia{
X \ar[r]^(0.42){(\alpha,{\tiny\bullet})}\ar[d]^{\mu} & Y\times BT \ar[d]^{\nu\times {\rm id}_{BT}} \\
V \ar[r]^(0.42){(\beta,{\tiny\bullet})}  & W\times BT
}
\eeq
where $\scriptstyle{\tiny\bullet}$ is the base point of $BT$. Details are left to the reader.
\end{proof}

\subsection{Graphs of groups}\label{Sgog}

We shall use the setting of Bass-Serre's theory of graph of groups, in the simplified version as exposed in Hatcher's book \cite[pp.~92--93]{Hatcher}. We list below the facts of this theory that we need.

Recall that a \dfn{graph of group} $\Xi$ consists of a connected graph $\Gamma$ with oriented edges, together with the assignation of a group $G_v$ for each vertex $v$ of $\Gamma$ and of a homomorphism $\mu_e\: G_v\to G_w$ for each oriented edge from $v$ to $w$. A space $K\Xi$ is obtained by putting $BG_v$ at each vertex $v$ and, for each edge $e$ from $v$ to $w$, the mapping cylinder of $B\mu_e$, i.e. $BG_v\times[0,1]$ with the gluings
$$
(x,0)\mapsto x \in BG_v   \ \hbox{ and } \ (x,1)\mapsto B\mu_e(x)\in BG_w \, .
$$
We set
$$
\calg(\Xi) = \pi_1(K\Xi) \, .
$$
The following theorem is proven in e.g. \cite[Theorem~1.B.11, p.~92]{Hatcher}.

\begin{Theorem}\label{thKxi} If the homomorphisms $\mu_e$ are all injective, then
$K\Xi$ is homotopy equivalent to $B\calg(\Xi)$
and the inclusions $BG_v \hookrightarrow K\Xi$ induce injective maps $\alpha_v\:G_v\into \calg(\Xi)$.
\mancqfd
\end{Theorem}

\begin{Corollary}\label{fin2}
Suppose that each $BG_v$ is homotopy equivalent to a finite complex of dimension $\leq 2$ and that,
when $v$ is the tail of an edge of $\Gamma$, $G_v$ is free (then of finite rank). Then $B\calg(\theta)$ is
homotopy equivalent to a finite complex of dimension $\leq 2$.  \mancqfd
\end{Corollary}

Let $\tilde \Xi=(\tilde G_v,\tilde \mu_e)$ and $\Xi=(G_v,\mu_e)$ be two graphs of groups based on the same graph $\Gamma$.
A \dfn{morphism from $\tilde \Xi$ to $\Xi$} is the data, for each vertex $v$ of $\Gamma$, of a homomorphism
$\varphi_v\:\tilde G_v\to G_v$ such that
$\varphi_w\pcirc\tilde\mu_e = \mu_e\pcirc \varphi_v$ for each edge $e$ from $v$ to $w$.

\begin{Lemma}\label{morphGra}
Suppose that all $\tilde\mu_e$ are injective. Given a morphism from $\tilde\Xi$ to $\Xi$,
there is a unique homomorphism $\varphi\:\calg(\tilde\Xi)\to\calg(\Xi)$ such that \\
$\varphi\pcirc\tilde\alpha_v=\alpha_v\pcirc\varphi_v$ for each vertex of $\Gamma$.
\end{Lemma}

\begin{proof}
A graph of groups may be seen as a direct system of groups and homomorphisms.
Applying Van-Kampen's theorem to $K\tilde\Xi$, we deduce from \thref{thKxi} that $\calg(\tilde\Xi)$ is the direct limit
of $\tilde\Xi$, whence the lemma.
\end{proof}

\subsection{Amalgamated products}

Let $\Xi$ be the graph of groups
$$
\Xi\ =  \big[\hsk{-3} \dia{R_1 & A \ar@{>->}[l]_(0.40){\mu_1} \ar@{>->}[r]^(0.45){\mu_2} & R_2} \hsk{-2} \big] \ .
$$
The group $G=\calg(\Xi)$ is then the free product with amalgamation
$$
G=\calg(\Xi) \approx R_1 * R_2 \big/\{\mu_1(a)=\mu_2(a) \hbox{ for all } a\in A\} \, .
$$
Let
$$
\tilde \Xi\ =  \big[\hsk{-3} \dia{\tilde R_1 & \tilde A \ar@{>->}[l]_(0.4){\tilde\mu_1} \ar@{>->}[r]^(0.45){\tilde\mu_2} & \tilde R_2} \hsk{-2} \big] \ ,
$$
giving rise to $\tilde G=\calg(\tilde\Xi)$ and consider a morphism
$$
\big(\varphi_1\:\tilde R_1\to R_1\, ,\,\varphi_A\:\tilde A\to A\, ,\, \varphi_2\:\tilde R_2\to R_2\big)
$$
from $\tilde\Xi$ to $\Xi$, giving rise to a homomorphism $\varphi\:\tilde G\to G$ (see \lemref{morphGra}).
With these notations, we shall prove the following

\begin{Proposition}\label{Pamal}
Suppose that $\mu_1$ and $\mu_2$ are injective. Suppose also that
$\varphi_1$ and $\varphi_2$ are isomorphism and that $[A:\varphi_A(\tilde A)]<\infty$.
Then
\sk{1}
(1) $\varphi\:\tilde G\to G$ is surjective;
\sk{1}
(2) For any $\bbq G$-module $\calm$, the homomorphism $\varphi^*\: H^*(G;\calm) \to H^*(\tilde G;\calm)$ is injective;
\sk{1}
(3) $\theta_\varphi^\bbq=0$.
\end{Proposition}

For an application of \proref{Pamal}, see \exref{HigEx}.

\begin{proof}
Point (1) is obvious since $\varphi_1$ and $\varphi_2$ are surjective. Point (2)
implies Point (3), since $\varphi^*(\theta_\varphi^\bbq)=0$  by \lemref{thetaanihil}.
It remains to establish (2).

The Mayer-Vietoris sequences for $K\tilde\Xi$ and $K\Xi$, in cohomology in the $\bbq G$-module $\calm$ produce a commutative diagram
$$
\dia{
H^{k-1}(R_1)\oplus H^{k-1}(R_2) \ar[r] \ar[d]^{\varphi_1^{k-1}\oplus\varphi_2^{k-1}}_\approx &
H^{k-1}(A) \ar[r] \ar@{>->}[d]^{\varphi^{k-1}_A} & H^k(G) \ar[r] \ar[d]^{\varphi^k} &
H^k(R_1)\oplus H^k(R_2) \ar[d]^{\varphi_1^{k}\oplus\varphi_2^{k} }_\approx \\
H^{k-1}(\tilde R_1)\oplus H^{k-1}(\tilde R_2) \ar[r] & H^{k-1}(\tilde A) \ar[r]  & H^k(\tilde G)
\ar[r] & H^k(\tilde R_1)\oplus H^k(\tilde R_2) \\
}
$$
As $[A:\varphi_A(\tilde A)]<\infty$, the homomorphism $\varphi_A^*$ is injective by \lemref{Ltransfer}.
By the usual chasing diagram argument proving the five-lemma, one deduces that $\varphi^k$ is injective for all $k\geq 0$.
\end{proof}

\subsection{HNN-extensions}\label{Shnn}

Consider the graph of groups
\beq{gratheta}
\Xi\ =  \big[\hsk{-3} \dia{ A \ar@/^/@{>->}[r]^{\mu_1}  \ar@/_/@{>->}[r]_{\mu_2} & R} \hsk{-2} \big] \ .
\eeq
Then $G=\calg(\Xi)$ is the HNN-extension
\beq{preshnn}
G=\calg(\Xi) = \langle t \rangle * R \big/ \{t^\mun \mu_1(a)t =\mu_2(a)  \hbox{ for all } a\in A \}
\eeq
(see \cite[Example~1B.13, p.~93]{Hatcher}). Consider another graph of groups:
\beq{grathetaCopy}
\tilde\Xi\ =  \big[\hsk{-3} \dia{ \tilde A \ar@/^/@{>->}[r]^{\tilde \mu_1}  \ar@/_/@{>->}[r]_{\tilde \mu_2} & \tilde R} \hsk{-2} \big] \ .
\eeq
giving rise to the group $\tilde G=\calg(\tilde\Xi)$. Let $(\varphi_A,\varphi_R)$ be a morphism
of graphs of groups from $\tilde\Xi$ to $\Xi$ (see Subsection~\ref{Sgog}), generating a homomorphism
$\varphi\:\tilde G \to G$.
With these notations, one has the following result.

\begin{Proposition}\label{Phnn}
 Suppose that
$\tilde\mu_1$, $\tilde\mu_2$, $\mu_1$, $\mu_2$, $\varphi_A$ and $\varphi_R$ are injective homomorphisms
such that
$$[A:\varphi_A(\tilde A)]=[R,\varphi_R(\tilde R)]<\infty \ , \
[\tilde R:\tilde\mu_1(\tilde A)]=[R,\mu_1(A)]<\infty
$$  and
$[\tilde R:\tilde\mu_2(\tilde A)]=[R,\mu_2(A)]<\infty$.
Then, the induced homomorphism $\varphi\:\tilde G\to G$ satisfies the following properties:
\sk{1}
(1) For any $\bbq G$-module $\calm$, the homomorphism $\varphi^*\: H^*(G;\calm) \to H^*(\tilde G;\calm)$ is injective.
\sk{1}
(2) If $\varphi$ is surjective then $\theta_\varphi^\bbq=0$.
\end{Proposition}

For an application of \proref{Phnn}, see \exref{BSEx}.

\begin{proof}
Point (1) implies Point (2), since $\varphi^*(\theta_\varphi^\bbq)=0$  by \lemref{thetaanihil}.
The proof of (1) uses the "Mayer-Vietoris" sequence for HNN-extension \cite{BieriMV}, for the cohomology with coefficient in the $\bbq G$-module $\calm)$.
This exact sequence is functorial, so one gets a commutative diagram
\beq{MVNeu}
\dia{
H^{k-1}(R)\ar@{>->}[d]^(0.42){\varphi^{k-1}_R} \ar[r]^\alpha &  H^{k-1}(A) \ar@{>->}[d]^(0.42){\varphi^{k-1}_A}\ar[r]^\delta &  H^k(G)
\ar[d]^(0.42){\varphi^k} \ar[r] & H^k(R) \ar@{>->}[d]^(0.42){\varphi^k_R}\\
H^{k-1}(\tilde R) \ar[r]^{\tilde\alpha} \ar@/^/@{.>}[u]^{\rm{tr^*_R}}
&  H^{k-1}(\tilde A)  \ar[r]^{\tilde \delta} \ar@/^/@{.>}[u]^{\rm{tr^*_A}} &  H^k(\tilde G) \ar[r] & H^k(\tilde R)
}
\eeq
where
\beq{formalpha}
\tilde\alpha=\tilde\mu_1^*-\tilde\mu_2^* \quad \hbox{ and } \quad \alpha=\mu_1^*-\mu_2^* \
\eeq
The hypotheses guarantee the injectivity of $\varphi^*_A$ and $\varphi^*_R$ using \lemref{Ltransfer}.
These hypotheses also imply that the diagrams
\sk{1}\hsk{20}
\begin{minipage}{4cm}
$
\dia{
\tilde A \ar[r]^{\tilde\mu_1} \ar[d]^{\varphi_A} & \tilde R \ar[d]^{\varphi_R}  \\
A \ar[r]^{\mu_1} & R
}
$ \hsk{3} and
\end{minipage}
\begin{minipage}{4cm}
$
\dia{
\tilde A \ar[r]^{\tilde\mu_2} \ar[d]^{\varphi_A} & \tilde R \ar[d]^{\varphi_R}  \\
A \ar[r]^{\mu_2} & R
}
$
\end{minipage} \sk{1}\noindent
are both of the form of Diagram~\eqref{LtrFun1}. Therefore, using \eqref{formalpha},
\lemref{LtrFun} implies that  Diagram~\eqref{MVNeu} commutes for the transfer homomorphisms: $\alpha\pcirc\rm{tr^*_R}=\rm{tr^*_A}\pcirc\tilde\alpha$. Set $m=[R:\varphi_R(\tilde R)]$.

We are now ready to prove that $\varphi^k\:H^k(G)\to H^k(\Gamma)$ is injective.
Let $x\in\ker \varphi^k$. As $\varphi^k_R$ is injective, there exists $y\in H^{k-1}(A)$ such that $\delta(y)=x$. Then $\tilde\delta\pcirc \varphi^{k-1}_A(y)=0$, so
$\varphi^{k-1}_A(y)=\tilde\alpha(z)$ for some $z\in H^{k-1}(\tilde R)$. One has
$$
\alpha\pcirc\rm{tr^*_R}(z)= \rm{tr^*_A}\pcirc\tilde\alpha(z) = \rm{tr^*_A}\pcirc\varphi_A^{k-1}(y) = my \, ,
$$
which implies that $mx=0$. As $\calm$ is a $\bbq G$-module, we get that $x=0$, proving that $\varphi^k$ is injective.
\end{proof}

We finish this subsection with an addendum to \proref{Phnn}. Let $T$ be a group. We \dfn{thicken} the graphs of groups
$\Xi$ and $\tilde\theta$ of~\eqref{gratheta} and~\eqref{grathetaCopy} in the following way

\begin{minipage}{6cm}
$
\tilde\Xi_T\ =  \big[\hsk{-3} \dia{ \tilde A \ar@/^/@{>->}[r]^{\tilde \mu_1}
\ar@/_/@{>->}[r]_{\tilde \mu_2} & \tilde R \times T} \hsk{-2} \big]
$  \hsk{6}  and
\end{minipage}
\begin{minipage}{6cm}
$
\Xi_T\ =  \big[\hsk{-3} \dia{ A \ar@/^/@{>->}[r]^{\mu}  \ar@/_/@{>->}[r]_{\mu_2} & R\times T} \hsk{-2} \big] \ .
$
\end{minipage}
The morphism $(\varphi_A,\varphi_R)$  from $\tilde \Xi$ to $\Xi$ can be \dfn{thickened} by $T$ into the morphism
$(\varphi_A,\varphi_R\times {\rm id}_T)$  from $\tilde \Xi_T$ to $\Xi_T$. If $(\varphi_A,\varphi_R)$
induces a homomorphism $\varphi\:\calg(\tilde\Xi)\to\calg(\Xi)$, we call
$\varphi_T\:\calg(\tilde\Xi_T)\to\calg(\Xi_T)$ the morphism induced by $(\varphi_A,\varphi_R\times {\rm id}_T)$.
We refer $\varphi_T$ as $\varphi$ \dfn{thickened with $T$}.

\begin{Proposition}\label{PhnnAdd}
Let $(\varphi_A,\varphi_R)$ be a morphism from $\tilde\Xi$ to $\Xi$ satisfying all the hypotheses
of \proref{Phnn} and let $T$ be a group. Then, Conclusions (1) and (2) of \proref{Phnn} hold true for the homomorphism $\varphi_T\:\calg(\tilde\Xi_T)\to\calg(\Xi_T)$ obtained by thickening $\varphi$ with $T$.
\end{Proposition}

For an application of \proref{PhnnAdd}, see \exref{NeumannEx}.

\begin{proof}
The proof is the same as that of \proref{Phnn}, using Addendum~\ref{LtrFunAdd} for the commutation with the transfer homomorphisms.
\end{proof}

\section{Self-geomorphisms}\label{Selfgeo}

Let $\varphi\:G\onto G$ be a self-epimorphism. We say that $\varphi$ is a \dfn{self-geomorphism} if there exists
$(M,j_M)\in\calc_G^n$ and a nonzero degree self-map $f\:M\to M$ making the following diagram
\beq{Dselfgeo}
\dia{
M \ar[r]^f \ar[d]_(.42){j_M} & M \ar[d]^(.42){j_M} \\
BG \ar[r]^{B\varphi} & BG
}
\eeq
homotopy commutative. (Warning: we do not ask that {\it any} $(M,j_M)\in\calc_G^n$ enjoys this property).
When $K=\ker\varphi \neq \{1\}$, $\varphi$ is a non-hopfian epimorphism makes $G$ a \dfn{non-Hopfian group}.

\begin{Theorem}\label{nonHopfthm}
Let $\varphi\:G\onto G$ be a self-epimorphism. Suppose that $BG$ has the homotopy type of a finite
$2$-dimensional complex and that $\theta_\varphi^\bbq=0$.
Then, $\varphi$ is a self-geomorphism.
\end{Theorem}

\begin{Corollary}
Let $\varphi\:G\fl{\approx} G$ be an automorphism. Suppose that $BG$ has the homotopy type of a finite
$2$-dimensional complex. Then, $\varphi$ is a self-geomorphism. \mancqfd
\end{Corollary}

\begin{proof}[Proof of \thref{nonHopfthm}]
The pair $(M,j_M)$ is constructed as follows.
Let $j_L\: L\to BG$ be a homotopy equivalence with $L$ a finite $2$-dimensional complex.
let $\Sigma^n_L$ be the boundary of a regular neighborhood $U_L$ of an embedding of $L$ into $\bbr^{n+1}$ ($n\geq 6$).
The map
$$
j_\Sigma : \Sigma \hookrightarrow U_L \raisebox{2pt}{$\scriptstyle\searrow$} L \fl{j_L} BG
$$
makes $(\Sigma,j_\Sigma)$ an element of $\calc^n_G$. We set $(M,j_M)=(\Sigma,j_\Sigma)$ for $n=6$.
Note that $\Sigma$ is $3$-antisimple.

Let $K=\ker\varphi$. As in \eqref{PantisDia1}, consider the pull-back diagram
\beq{pbdia2}
\dia{
\tilde L_K \ar[r] \ar[d]^= & Y \ar[r]^{b}   \ar[d]_{j_Y} & \Sigma \ar[d]^{j_{\scriptscriptstyle \Sigma}} \\
\tilde L_K \ar[r] & L \ar[r]^{B\varphi\pcirc j_L } & BG  \ar@{}[ul]|{\rm PB}
}  \ .
\eeq
As $\Sigma$ is homologycally $3$-antisimple, the proof of \proref{Pantis} show that
$H_*b\: H_6(Y;\bbq)\to H_6(\Sigma;\bbq)$ is surjective. Therefore, there exists a class $u\in H_6(Y;\bbz)$ such that $H_*b(u)\neq 0$ in $H_6(M;\bbz)$.

Consider the Attyah-Hirzebruch spectral sequence for the framed bordism $\Omega_*^{\rm fr}(X)$
for a space $X$
\beq{AHSS}
E^2_{p,q}= H_p(X;\Omega_q^{\rm fr}(pt))  \Rightarrow  \Omega_{p+q}^{\rm fr}(X) \, .
\eeq
As $\Omega_q^{\rm fr}(pt) \approx \pi_q^S$ is finite for $q>0$, one deduces that
$\Omega_p^{\rm fr}(X)\otimes \bbq \to H_p(X;\bbq)$ is an isomorphism. Therefore, for $X=Y$, there exists a closed framed $6$-manifold $T$ and a map $h\:T\to Y$ such that $H_*h([T])=ku$ with $k\neq 0$.

Another consequence of the Attyah-Hirzebruch spectral sequence concerns $\Omega_p^{\rm fr}(L)$.
As $L$ is a $2$-dimensional complex and as
$\Omega_4^{\rm fr}(pt)=\Omega_5^{\rm fr}(pt)=0$, one deduces,
from \eqref{AHSS} with $X=L$, that both maps $pt\to Y \to pt$ induce isomorphisms
\beq{AHSS2}
\Omega_6^{\rm fr}(pt)\fl{\simeq} \Omega_6^{\rm fr}(L)\fl{\simeq} \Omega_6^{\rm fr}(pt) \ .
\eeq
Let $\bar T = T\sharp (-T)$; extend $h$ to $\bar h \:\bar T\to Y$ by sending $-T$ to the base point.
The map
\beq{mapbarj}
\bar j=j_Y\pcirc\bar h\: \bar T\to L
\eeq
represents an element of $\Omega_6^{\rm fr}(L)$.
As $\bar T$ represents zero in $\Omega_6^{\rm fr}(pt)$ so does $\bar j$ in $\Omega_6^{\rm fr}(L)$
by \eqref{AHSS2}. Therefore, there exists a compact framed $7$-manifold $W$ with ${\rm Bd}W=\bar T$ and a map $\beta\:W\to L$ extending $\bar j$.
Let $j_W=j_L\pcirc\beta\: W\to BG$. As $\pi_2(BG)=0$, by framed surgery in degree $\leq 2$
(see \cite[Lemma~6.2]{KervaireMilnor}), one may suppose that $j_W$ is $3$-connected. By obstruction theory, the map
$j_L \: L\to BG$ admits a homotopy lifting
$$
\dia{
& W \ar[d]^{j_W}  \\
L  \ar@{-->}[ru]^{\gamma} \ar[r]^{j_L} &  BG
}
$$
One may assume that $\gamma$ is an embedding into the interior of $W$.
Let $R$ be a compact regular neighborhood of $\gamma(L)$ in ${\rm int}W$ and let $V=W-{\rm int}R$.
We keep the notation $\beta\:V\to L$ for the restriction to $V$ of $\beta\:W\to L$.

The $7$-thickenings of $L$ are classified by their stable normal bundles \cite[Proposition~5.1]{WallThick}. As $W$ is framed, the thickening $R$ is diffeomorphic to $U_L$. Hence, $V$ is a cobordism between $\bar T$ and $\Sigma={\rm Bd\,}R$.

The map $\bar h\:\bar T\to Y$ of \eqref{mapbarj}
may be considered as a homotopy lifting of $\bar j$:
$$
\dia{
& Y \ar[d]^{j_Y} \\
\bar T \ar@{-->}[ru]^{\bar h} \ar[r]^{\bar j} &  L
}
$$
We claim that this lifting extends to one of $\beta\:V\to BG$:
$$
\dia{
&&  Y \ar[d]^{j_Y} \\
\bar T
\ar@/^10pt/[rru]^{\bar h} \ar@{}[r]^(.2){}="a"^(.90){}="b" \ar@{^{(}->}  "a";"b"  & V  \ar@{-->}[ru]^(0.44){\hat h} \ar[r]^{\beta} & L &   \kern -10mm \simeq BG
}
$$
This follows from the following two facts.

(1) The homomorphism $\pi_*\gamma$ induces an isomorphism $\pi_i(L)\fl{\approx}\pi_i(W)$ for $i\leq 2$. By the classical technique of handle elimination \cite{KeBMS}, the cobordism
$(V,{\rm Bd}R)$ admits a handle decomposition with handles of index $\geq 3$. The dual handle decomposition
of $(V,\bar T)$ has then handles of index $\leq 4$. As $\bar T$ and $V$ are connected and
$\pi_1(\bar T)\to\pi_1(V)=\pi_1(W)$ is surjective,
the handles of index $\leq 1$ may be eliminated. Therefore, $(V,\bar T)$ admits a handle decomposition
with handles of index $2$, $3$ and~$4$.

\sk{1}
(2) The fiber of $j_Y$ is $3$-connected: this fiber is the universal covering $\tilde\Sigma$ of~$\Sigma$ (as in Diagram~\eqref{pbdia}) and, so, it is simply connected. Since $L$ is aspherical, by general position in $U_L$,
one also has $\pi_i(\Sigma)=0$ for $i=2,3$.

By obstruction theory, (1) and (2) guarantee the existence of $\hat h$.

\sk{1}
Let $F=b\pcirc\hat h \: V\to \Sigma$ and let
$f\:\Sigma\to \Sigma$ be the restriction of $F$ to $\Sigma\subset V$.
As $f$ is cobordant to $b\pcirc \bar h$, one has
${\rm deg\,}f = {\rm deg\,}(b\pcirc \bar h) \neq 0$.

\sk{1}
It remains to check the $\pi_1$-identifications. By general position, $\gamma\:L\to R$ factors through
$\Sigma={\rm Bd\,}R$. Let $\gamma'\: R\to L\simeq BG$ be the homotopy inverse of $\gamma$.
As said above, $R$ is diffeomorphic to $U_L$ and plays the same role. Thus the composition
$\Sigma\subset R \fl{\gamma'} BG$ coincides with $j_\Sigma$. One checks that the following diagram
$$
\dia{
\Sigma \ar@{}[r]^(.3){}="a"^(.90){}="b" \ar@{^{(}->}  "a";"b" \ar[dr]^{j_\Sigma} \ar@/^15pt/[rr]^{f}
& V  \ar[r]^(0.45)F \ar[d]^{\beta} & \Sigma \ar[d]^{j_\Sigma} \\
& BG \ar[r]^{B\varphi} & BG
}
$$
is homotopy commutative, which guarantees the homotopy commutativity of Diagram~\eqref{Dselfgeo}.
\end{proof}

\begin{Remark}\label{nonHopfrm} \rm
In the proof of \thref{nonHopfthm}, the self-epimorphism $\varphi\: G\onto G$ is realized
by $f\:M\to M$ in dimension $6$. It can then also be realized in dimension $n\geq 8$ by
$f\times {\rm id} \: M\times S^{n-6} \to  M\times S^{n-6}$. For $n=7$, this realizes
$\varphi\times {\rm id} \: G\times\bbz\to G\times\bbz$.
\end{Remark}

We shall now give three families of examples of self-epimorphisms satisfying the the hypotheses of \thref{nonHopfthm}
and thus realizable by self-geomorphisms. They correspond to the first three historical examples of
finitely presented non-hopfian groups.

\begin{Example}\label{HigEx} The Higman non-hopfian epimorphisms. \rm
These is historically the first family of non-hopfian self-epimorphisms of finitely presented groups \cite{higmannProper},
constructed by G.~Higman in 1951. We extract here a particular case, already done in \cite{hausmannHopf},
where the example is wrongly attributed to B.H.~Neuman. Our presentation here is slightly different.

Let $R$ be the group given by the presentation
\beq{Npres}
R = \langle z,t \mid tzt^\mun = z^d\rangle  \, .
\eeq
with $d\geq 2$ (Higman considers only the case $d=2$).
The correspondence $t\mapsto t$ and $z\mapsto tzt^\mun$ generates an isomorphism
$\varphi_R\:R\fl{\approx} R$ (its inverse is generated by $t\mapsto t$ and $z\mapsto t^\mun zt$).
Note that $\varphi_R(z)=z^d$. (NB: if $R$ is seen as the semidirect product of $\langle t \rangle$
with $\bbz[1/d]$, then $\varphi_R(z)=d\cdot z$ for $z\in \bbz[1/d]$.)

Let $R_i$ ($i=1,2$) be two copies of $R$ with generators $z_i$ and $t_i$. Consider the graph of groups
$$
\Xi\ =  \big[\hsk{-3} \dia{R_1 & A \ar@{>->}[l]_(.4){\mu_1} \ar@{>->}[r]^(.45){\mu_2} & R_2} \hsk{-2} \big]
$$
with $A=\langle z\rangle$ and $\mu_i(z)=z_i$. Then $G=\calg(\Xi)$ is the amalgamated product
$$
G=\calg(\Xi) \approx R_1 * R_2 \big/\{\mu_1(a)=\mu_2(a) \hbox{ for all } a\in A\} \, .
$$
Consider the morphism from $\Xi$ to itself determined by
$(\varphi_1,\varphi_A,\varphi_2)$ with $\varphi_j\:R_j\to R_j$ equal to $\varphi_R$ and $\varphi_A(z)=z^d$.
The induced endomorphism $\varphi\:G\to G$ (see \lemref{morphGra}) is surjective, since the $\varphi_j$'s are surjective. The element  $x=t_1^\mun z_1 t_1 t_2^\mun z_2^\mun t_2 \in G$ satisfies $\varphi(x)=z_1z_2^\mun = 1$
while, since $d\geq 2$, $x\neq 1$ by the normal form theorem for amalgamated products \cite[p.187]{LynSch}.
Therefore, $\varphi$ is a non-hopfian self-epimorphism of $G$.

We now prove that $\varphi$ is a self-geomorphism, by showing that the hypotheses of
\thref{nonHopfthm} are satisfied. The (cyclically reduced) word $t zt^\mun z^{-d}$
is not a proper power in the free group $\langle z,t\rangle$ since the
the element $t$ (or $t^\mun$ or $z$) occurs with multiplicity one. Therefore, the $2$-complex associated to the presentation \eqref{Npres} is aspherical (see e.g. \cite{DyerVasquez}), and thus $BR$ is homotopy equivalent to a finite $2$-dimensional complex.
By \corref{fin2}, $BG$ is homotopy equivalent to a finite $2$-dimensional complex. That $\theta_\varphi^\bbq=0$ follows from \proref{Pamal}.
\mancqfd
\end{Example}

\begin{Example}\label{NeumannEx} The Neumann non-hopfian epimorphisms (1953, \cite{NeumannHopf}) \rm
Consider the free abelian group $R=\langle b,c\, |\, [b,c]=1\rangle$ and the graph of groups
\beq{graneu}
\Xi\ =  \big[\hsk{-3} \dia{ \langle a \rangle \ar@/^/@{>->}[r]^{\mu_1}  \ar@/_/@{>->}[r]_{\mu_2} & R} \hsk{-2} \big]
\ , \hbox{ with }  \mu_1(a)=b \ \hbox{ and } \mu_2(a)=b^r \ ,
\eeq
with $r\geq 2$.
Then $G=\calg(\Xi)$ is the HNN-extension
$$
G = \langle t,b,c \, |\, t^\mun b t = b^r , [b,c]=1 \rangle   \ .
$$
Consider the morphism $(\varphi_{\langle a \rangle},\varphi_R)$ from $\Xi$ to itself, where
$\varphi_{\langle a \rangle}=a^r$, $\varphi_R(b)=b^r$ and  $\varphi_R(c)=c$.
It induces an endomorphism $\varphi\:G\to G$.
Let $b_1=t b t^\mun$. One has $\varphi(b_1)=b$, proving that $\varphi$ is surjective.
But $\varphi([b_1,c]) = [b,c] =1$ while, as $r\geq 2$,
$[b_1,c]\neq 1$ by Britton's Lemma \cite[p.~181]{LynSch}. Thus, $\varphi$ is a non-hopfian self-epimorphism.

We now prove that $\varphi$ is a self-geomorphism, by showing that the hypotheses of
\thref{nonHopfthm} are fulfilled. That $BG$ is homotopy equivalent to a finite $2$-dimensional complex
follows from \corref{fin2}. As for $\theta_\varphi^\bbq=0$, we note that $\Xi=\Xi'_{\langle c\rangle}$,
the thickening with $\langle c \rangle$ of
\beq{graneuprime}
\Xi'\ =  \big[\hsk{-3} \dia{ \langle a \rangle \ar@/^/@{>->}[r]^{\mu_1}  \ar@/_/@{>->}[r]_{\mu_2}
& \langle b \rangle }
\hsk{-2} \big]
\ , \hbox{ with }  \mu_1(a)=b \ \hbox{ and } \mu_2(a)=b^r
\eeq
and that $\varphi=\varphi_{\langle c \rangle}$, the thickening of $\varphi$ with $\langle c \rangle$
(see the end of Subsection~\ref{Shnn}). Therefore, $\theta_\varphi^\bbq=0$ follows by \proref{PhnnAdd}.
\mancqfd
\end{Example}

\begin{Example}\label{BSEx} Baumslag-Solitar non-hopfian epimorphisms. \rm (see \cite{BauSol},\cite[p.197]{LynSch})
Let $k,\ell>1$ be two integers having not the same set of prime divisors.
The \dfn{Baumslag-Solitar group} ${\rm BS}(k,\ell)$ is defined by the presentation
\beq{BSpres}
{\rm BS}(k,\ell) = \langle b,t \, |\, t^\mun b^kt = b^\ell\rangle
\eeq
This presentation makes $G ={\rm BS}(k,\ell)$ an HNN-extension. Indeed,
$G=\calg(\Xi)$ where $\xi$ is the graph of groups
\beq{graBS}
\Xi\ =  \big[\hsk{-3} \dia{ \langle a \rangle \ar@/^/@{>->}[r]^{\mu_1}  \ar@/_/@{>->}[r]_{\mu_2}
& \langle b \rangle }
\hsk{-2} \big]
\ , \hbox{ with }  \mu_1(a)=b^k \ \hbox{ and } \mu_2(a)=b^\ell \ .
\eeq
Note that $k$ and $\ell$ play a symmetric role, since the correspondence $t\mapsto t^\mun$ and $b\mapsto b$ makes ${\rm BS}(k,\ell)$ isomorphic to ${\rm BS}(\ell,k)$. So, without loss of generality, we may assume that there exists a prime $p$ dividing $k$ but not $\ell$. Set $k=mp$.

The correspondence $t\mapsto t$ and $b\mapsto b^p$ defines an endomorphism $\varphi$ of $G$
which is surjective: indeed, $\varphi(G)$ contains $b^p$, then $b^k$, then $b^\ell$ and
$p$ and $\ell$ are relatively prime.
Now, the commutator $[t^\mun b^m t,b]$ is obviously in $\ker\varphi$  and is not trivial
by Britton's Lemma \cite[p.~181]{LynSch}. Thus, $\varphi$ is a non-hopfian self-epimorphism.

We now prove that $\varphi$ is a self-geomorphism, by showing that it satisfies the hypotheses of
\thref{nonHopfthm}.
That $BG$ is homotopy equivalent to a finite $2$-dimensional complex follows from \corref{fin2}.
Also, $\varphi\:G\to G$ comes from the morphism from $\Xi$ to itself given by $\varphi_{\langle a \rangle}(a)=a^p$
and $\varphi_{\langle b \rangle}(b)=b^p$. One deduces that $\theta_\varphi^\bbq=0$ by \proref{Phnn}.
\mancqfd
\end{Example}

\begin{Remark}\label{RHopf} The classical Hopf problem \rm is the following. Let $M$ be
a closed oriented manifold and $f\: M\to M$ be a self-map of degree $\pm 1$. Is
$\pi_1f$ an isomorphism? Or, see \cite{hausmannHopf}, is $f$ a homotopy equivalence? These questions remain open because the material of this section permits examples of self-geomorphisms of any degree, except $\pm 1$.
\mancqfd\end{Remark}


\sk{5}\noindent
University of Geneva\\
Section de Math\'ematiques\\
Case postale 64\\
CH-1211 Gen\`eve 4, Switzerland\\
jean-claude.hausmann@unige.ch

\end{document}